\documentclass[11pt]{amsart}

\usepackage[margin=1.1in]{geometry}
\usepackage{amsmath,amssymb,amsthm}
\usepackage{booktabs}
\usepackage{enumitem}
\usepackage[hidelinks]{hyperref}

\newtheorem{theorem}{Theorem}[section]
\newtheorem{lemma}[theorem]{Lemma}
\newtheorem{proposition}[theorem]{Proposition}
\newtheorem{corollary}[theorem]{Corollary}
\theoremstyle{definition}
\newtheorem{definition}[theorem]{Definition}
\newtheorem{example}[theorem]{Example}
\theoremstyle{remark}
\newtheorem{remark}[theorem]{Remark}
\newtheorem{question}[theorem]{Question}

\newcommand{\cF}{\mathcal{F}}
\newcommand{\dom}{\succcurlyeq}
\newcommand{\N}{\mathbb{N}}

\title[The Erd\H{o}s Matching Conjecture for three disjoint edges]{The Erd\H{o}s Matching Conjecture for families\\ with no three pairwise disjoint edges:\\ the cases $r=4$, $5$ and $6$}

\author{Daniel-Antoniu Bence-Muk}
\email{bencemukdaniel@gmail.com}

\date{November 27, 2026}

\begin{document}


\begin{abstract}
Let $f(n;r,k)$ be the largest number of edges in an $r$-uniform hypergraph on $n$ vertices with no $k$ pairwise disjoint edges. Erd\H{o}s conjectured in 1965 that, for $n\ge rk-1$, the value $f(n;r,k)$ equals $\max\{\binom{rk-1}{r},\binom{n}{r}-\binom{n-k+1}{r}\}$. We prove the case $k=3$ for $r\in\{4,5,6\}$ and all $n\ge 3r-1$. The intermediate cases $r=4$, $13\le n\le 17$; $r=5$, $16\le n\le 22$; and $r=6$, $19\le n\le 27$ lie between Kleitman's theorem for $n=rk$ and Frankl's bound for $n\ge (2k-1)r-k+1$. To our knowledge, for $r=5$ and $r=6$ we give the first unconditional proof of these cases, and for $r=4$ the first formally verified one. The proof combines shifting, a link recursion for shifted families, $f(n;r,3)\le f(n-1;r,3)+{}$\allowbreak$f(n-1;r-1,3)$, and five exact linear programming certificates for the base cases $(r,n)=(2,7)$, $(3,10)$, $(4,13)$, $(5,16)$ and $(6,19)$. The key new ingredient is a family of valid inequalities for shifted families, which we call \emph{pair inequalities}. With them, the LP relaxation of each base case is exactly tight; without them, the relaxation for $(5,16)$ is off by more than $138$. All certificates are checked in exact integer arithmetic. The whole proof, including the cases $n\le 3r$, is formalized in Lean~4, with every certificate evaluated in the kernel.
\end{abstract}

\maketitle
\enlargethispage{2pt}

\section{Introduction}

For integers $r,k\ge 1$ and $n$, let $f(n;r,k)$ be the maximum size of a family $\cF\subseteq\binom{[n]}{r}$ that contains no $k$ pairwise disjoint members, i.e.\ whose matching number is at most $k-1$. Two natural constructions are
\[
\binom{[rk-1]}{r}\qquad\text{and}\qquad \Big\{F\in\tbinom{[n]}{r}: F\cap[k-1]\ne\emptyset\Big\}.
\]
The first is a clique on $rk-1$ vertices; the second is a $(k-1)$-star. Neither contains $k$ pairwise disjoint edges.

\begin{quote}
\textbf{Erd\H{o}s Matching Conjecture} \cite{E65} (Problem \#1020 at erdosproblems.com). For $r\ge 3$, $k\ge 1$ and $n\ge rk-1$,
\[
f(n;r,k)=\max\Big\{\binom{rk-1}{r},\ \binom{n}{r}-\binom{n-k+1}{r}\Big\}.
\]
\end{quote}

The case $k=2$ is the Erd\H{o}s--Ko--Rado theorem \cite{EKR61}, and the graph case $r=2$ is due to Erd\H{o}s and Gallai \cite{EG59}. Kleitman \cite{K68} settled $n=rk$. Erd\H{o}s \cite{E65} proved the conjecture for $n$ sufficiently large. The threshold was lowered by Bollob\'as, Daykin and Erd\H{o}s \cite{BDE76} and by Huang, Loh and Sudakov \cite{HLS12}. Frankl \cite{F13} then proved it for
\begin{equation}\label{eq:frankl}
n\ \ge\ (2k-1)r-(k-1).
\end{equation}
For $r=3$ the conjecture is completely solved: \L uczak and Mieczkowska \cite{LM14} handled large $k$, and Frankl \cite{F17a} proved all cases. Further progress includes Frankl's theorem in a range just above $n=rk$, where the clique is optimal \cite{F17b}, and the concentration method of Frankl and Kupavskii \cite{FK22}, which applies for $k$ sufficiently large. Recent work on $4$-uniform families \cite{FLMW26,HHL26} and on large matchings \cite{CSW26}, and the near-optimal linear range of Cao, Liu and Zhang \cite{CLZ26}, also assume that $k$ (or $n$) is large. A claimed proof of the full conjecture \cite{M26} has been withdrawn by its author. For $k=3$ and $r\in\{4,5,6\}$, the range strictly between $n=rk$ and~\eqref{eq:frankl} is $13\le n\le 17$ for $r=4$, $16\le n\le 22$ for $r=5$ and $19\le n\le 27$ for $r=6$. As far as we are aware, these cases are not covered by refereed or arXiv publications. In all three ranges the star is the larger construction, so results asserting that the clique is optimal do not apply.

A recent unrefereed, AI-assisted preprint addresses the case $r=4$: Babanskyy \cite{Ba26} claims a computer-assisted proof of the conjecture for $r=4$, for every matching size and every admissible $n$; this includes our $r=4$ range. That proof is not formally verified. Our proof is formally verified in its entirety (Section~\ref{sec:lean}). To our knowledge it is the first unconditional proof for $r=5$, $16\le n\le 22$ (a conditional treatment of $r=5$ appears in~\cite{Hu26}) and for $r=6$, $19\le n\le 27$, and the first formally verified proof for $r=4$, $13\le n\le 17$.

\begin{theorem}\label{thm:main}
Let $(r,n_r)\in\{(2,7),(3,10),(4,13),(5,16),(6,19)\}$. For every $n\ge n_r$,
\[
f(n;r,3)\;=\;\binom{n}{r}-\binom{n-2}{r}.
\]
In particular, in the intermediate ranges:
\[
\begin{array}{@{}r@{\quad}l@{}}
f(n;4,3), & n=13,\dots,17:\quad 385,\ 506,\ 650,\ 819,\ 1015;\\
f(n;5,3), & n=16,\dots,22:\quad 2366,\ 3185,\ 4200,\ 5440,\ 6936,\ 8721,\ 10830;\\
f(n;6,3), & n=19,\dots,27:\quad 14756,\ 20196,\ 27132,\ 35853,\ 46683,\\
 & \hphantom{n=19,\dots,27:\quad{}} 59983,\ 76153,\ 95634,\ 118910.
\end{array}
\]
\end{theorem}

For $n=3r-1$ the clique is all of $\binom{[n]}{r}$. For $n=3r$ the bound $f(3r;r,3)\le\binom{3r-1}{r}$ is Kleitman's theorem \cite{K68}; for $r=4,5,6$ it also follows from three further pair-inequality certificates (Proposition~\ref{prop:base}). Hence:

\begin{corollary}\label{cor:emc}
The Erd\H{o}s Matching Conjecture holds for $k=3$, $r\in\{4,5,6\}$ and all $n\ge 3r-1$.
\end{corollary}

The cases $r=2,3$ of Theorem~\ref{thm:main} are known. We include them because the proof is a single recursion in $r$, and it uses no outside input.

\subsection*{Method}
We use three ingredients.
\begin{enumerate}[label=(\roman*)]
\item By shifting, it suffices to bound left-shifted families, which are down-sets in the componentwise order on $r$-sets.
\item A link recursion (Lemma~\ref{lem:link}) gives $f(n;r,3)\le f(n-1;r,3)+f(n-1;r-1,3)$ for $n\ge 3r$. Pascal's rule then reduces Theorem~\ref{thm:main} to the five base cases $f(n_r;r,3)\le\binom{n_r}{r}-\binom{n_r-2}{r}$.
\item Each base case is a finite $0/1$ problem. We bound it by an explicit dual certificate for a linear relaxation.
\end{enumerate}
The natural relaxation uses monotonicity under shifting, a ``threshold'' cut and the matching inequalities $x_a+x_b+x_c\le 2$. For $r=5$ this relaxation is far from tight: it gives $2504.67$, while the target is $2366$. We introduce the \emph{pair inequality}
\[
x_e+x_c\le 1\qquad\text{whenever $e$ dominates two disjoint sets that both avoid $c$}.
\]
It holds for shifted families but does not follow from the other inequalities in the LP. With pair inequalities the relaxation is exactly tight in all five base cases (Table~\ref{tab:certs}).

\subsection*{Verification}
The certificates have at most $17615$ weighted inequalities and are checked in exact integer arithmetic by a short stand-alone program. The whole argument is formalized in Lean~4 with Mathlib \cite{Lean4,Mathlib}, together with Corollary~\ref{cor:emc}. Every certificate of Table~\ref{tab:certs} is evaluated inside the kernel, and the only axioms used are the standard ones (Section~\ref{sec:lean}).

\section{Shifted families}

Throughout, $[n]=\{0,1,\dots,n-1\}$. We write an $r$-set as its increasing tuple $e=(e_0<e_1<\dots<e_{r-1})$. For $r$-sets $a,b$ we write $a\dom b$ if $a_i\ge b_i$ for all $i$. A \emph{$3$-matching} is a set of three pairwise disjoint edges.

\begin{definition}
A family $\cF\subseteq\binom{[n]}{r}$ is \emph{left-shifted} if, whenever $e\in\cF$, $j\in e$, $i\notin e$ and $i<j$, we have $(e\setminus\{j\})\cup\{i\}\in\cF$.
\end{definition}

\begin{lemma}[Shifting, see \cite{F87}]\label{lem:shift}
If $\cF\subseteq\binom{[n]}{r}$ contains no $k$ pairwise disjoint members, then there is a left-shifted $\cF'\subseteq\binom{[n]}{r}$ with $|\cF'|=|\cF|$ that also contains no $k$ pairwise disjoint members.
\end{lemma}

\begin{proof}[Sketch]
For $i<j$, the compression $S_{ij}$ replaces $e$ by $e-j+i$ whenever $j\in e$, $i\notin e$ and $e-j+i\notin\cF$. It preserves size and uniformity. Suppose $S_{ij}(\cF)$ had a $k$-matching $M$. At most one member $e_0\in M$ is new, i.e.\ $e_0\notin\cF$; then $e_0\ni i$, $e_0\not\ni j$ and $e_0'=e_0-i+j\in\cF$.
\begin{itemize}
\item If no member of $M$ contains $j$, replace $e_0$ by $e_0'$.
\item Otherwise the member $e_1\ni j$ satisfies $e_1\not\ni i$ and $e_1-j+i\in\cF$. Replace the pair $e_0,e_1$ by $e_0',\,e_1-j+i$.
\end{itemize}
Either way we obtain a $k$-matching of $\cF$. Every nontrivial compression decreases $\sum_{e\in\cF}\sum_{x\in e}x$, so the process ends at a left-shifted family.
\end{proof}

\begin{lemma}\label{lem:downset}
A left-shifted family $\cF\subseteq\binom{[n]}{r}$ is a down-set for $\dom$: if $a\in\cF$ and $a\dom b$, then $b\in\cF$.
\end{lemma}

\begin{proof}
Induct on $\sum_i(a_i-b_i)$. If $a\ne b$, let $i$ be the least index with $a_i>b_i$. Then $a_i-1\ge b_i$, and if $i>0$ also $a_{i-1}=b_{i-1}<b_i\le a_i-1$; in either case $a_i-1\notin a$. Hence $a'=a-a_i+(a_i-1)\in\cF$, and $a'\dom b$ with a smaller sum.
\end{proof}

\section{The link recursion}

\begin{lemma}\label{lem:link}
Let $n\ge 3r$ and $r\ge1$. Let $\cF\subseteq\binom{[n]}{r}$ be left-shifted with no $3$-matching. Put
\[
\cF_0=\{e\in\cF: n-1\notin e\},\qquad \cF_1=\{e\setminus\{n-1\}: n-1\in e\in\cF\}.
\]
Then $|\cF|=|\cF_0|+|\cF_1|$. Moreover $\cF_0\subseteq\binom{[n-1]}{r}$ and $\cF_1\subseteq\binom{[n-1]}{r-1}$, and neither contains three pairwise disjoint members.
\end{lemma}

\begin{proof}
The claim for $\cF_0$ is clear, since $\cF_0\subseteq\cF$. Suppose $A_1,A_2,A_3\in\cF_1$ are pairwise disjoint. They cover at most $3r-3$ elements of $[n-1]$. Since $n-1\ge 3r-1$, there are distinct $u,v\in[n-1]\setminus(A_1\cup A_2\cup A_3)$. As $\cF$ is left-shifted, $A_2+u$ and $A_3+v$ lie in $\cF$. Together with $A_1+(n-1)$ they form a $3$-matching in $\cF$, a contradiction.
\end{proof}

Write $U(n,r)=\binom{n}{r}-\binom{n-2}{r}$. Pascal's rule gives
\begin{equation}\label{eq:pascal}
U(n,r)+U(n,r-1)=U(n+1,r).
\end{equation}

\begin{proposition}\label{prop:reduction}
Suppose $f(n_r;r,3)\le U(n_r,r)$ for each of the five pairs $(r,n_r)$ of Theorem~\ref{thm:main}. Then Theorem~\ref{thm:main} holds.
\end{proposition}

\begin{proof}
The lower bound $f(n;r,3)\ge U(n,r)$ comes from the $2$-star: every edge meets $\{0,1\}$, so three disjoint edges would need three distinct elements of $\{0,1\}$. For the upper bound, $f(n;1,3)=2=U(n,1)$ for $n\ge2$. Induct on $r=2,\dots,6$, and within each $r$ on $n\ge n_r$. For $n+1>n_r$ we have $n+1\ge 3r$, so Lemmas~\ref{lem:shift} and~\ref{lem:link} give
\[
f(n+1;r,3)\le f(n;r,3)+f(n;r-1,3).
\]
Here $n\ge n_r\ge n_{r-1}$, so by induction both terms are at most $U(n,r)$ and $U(n,r-1)$. Then~\eqref{eq:pascal} finishes the step. The explicit values follow by evaluating $U$.
\end{proof}

For instance, $f(17;5,3)\le f(16;5,3)+f(16;4,3)\le 2366+819=3185=U(17,5)$.

\section{Linear programming certificates}

Fix $(r,n)$ and a left-shifted $\cF\subseteq\binom{[n]}{r}$ with no $3$-matching. Let $x_e=\mathbf 1[e\in\cF]\in\{0,1\}$. Let $\tau=(2,5,8,\dots,3r-1)$, and for $i\in\{0,1,2\}$ let $m_i=(i,i+3,\dots,i+3(r-1))$. The sets $m_0,m_1,m_2$ are pairwise disjoint and partition $[3r]$.

\begin{lemma}[Valid inequalities]\label{lem:valid}
The vector $x$ satisfies:
\begin{enumerate}[label=\textup{(\Alph*)}]
\item[\textup{(S)}] \emph{Shift:} $x_u-x_v\le 0$ whenever $u\dom v$.
\item[\textup{(T)}] \emph{Threshold:} $x_e=0$ whenever $e\dom\tau$.
\item[\textup{(M)}] \emph{Matching:} $x_a+x_b+x_c\le 2$ whenever $a,b,c$ are pairwise disjoint.
\item[\textup{(P)}] \emph{Pair:} $x_e+x_c\le 1$ whenever there are $a,b$ such that $a,b,c$ are pairwise disjoint, $e\dom a$ and $e\dom b$.
\end{enumerate}
\end{lemma}

\begin{proof}
\textup{(S)} is Lemma~\ref{lem:downset}. For~\textup{(T)}, $e\dom\tau\dom m_i$ for each $i$, so $e\in\cF$ would force the $3$-matching $\{m_0,m_1,m_2\}$ into $\cF$. \textup{(M)} is the hypothesis. For~\textup{(P)}, if $e,c\in\cF$, then $a,b\in\cF$ by Lemma~\ref{lem:downset}, and $\{a,b,c\}$ is a $3$-matching.
\end{proof}

Inequality~\textup{(P)} is the new ingredient. Combining~\textup{(S)} with~\textup{(M)} only gives $2x_e+x_c\le 2$, which is weaker in the LP. The next lemma identifies, for each $c$, exactly which $e$ give a pair inequality. So one pair inequality per $c$ is enough.

\begin{lemma}\label{lem:canonical}
Let $c\in\binom{[n]}{r}$ with $n\ge 3r$, and write $[n]\setminus c=\{s_0<s_1<\dots<s_{n-r-1}\}$. For an $r$-set $e$, sets $a,b$ as in~\textup{(P)} exist if and only if
\[
e\dom\beta(c):=(s_1,s_3,\dots,s_{2r-1}).
\]
\end{lemma}

\begin{proof}
For ``if'', take $\alpha(c)=(s_0,s_2,\dots,s_{2r-2})$ and $\beta(c)$. These are disjoint, both avoid $c$, and $e\dom\beta(c)\dom\alpha(c)$.

For ``only if'', fix $i<r$. The elements $a_0,\dots,a_i,b_0,\dots,b_i$ are $2i+2$ distinct elements of $[n]\setminus c$, all at most $e_i$. Hence $s_{2i+1}\le e_i$.
\end{proof}

By~\textup{(S)}, every pair inequality is implied by the \emph{canonical} one, $x_{\beta(c)}+x_c\le 1$. Likewise, every matching inequality is implied by one in which $\{a,b,c\}$ partitions $[3r]$. To see this, let $\varphi$ be the order-preserving bijection from $a\cup b\cup c$ onto $[3r]$. Since $\varphi(w)\le w$, the sets $\varphi(a),\varphi(b),\varphi(c)$ partition $[3r]$ and are dominated by $a,b,c$. By~\textup{(S)}, $x_a+x_b+x_c\le x_{\varphi(a)}+x_{\varphi(b)}+x_{\varphi(c)}\le 2$.

\begin{lemma}[Certificate lemma]\label{lem:cert}
Let $\rho$ range over a finite list of inequalities $\ell_\rho(x)\le\gamma_\rho$ of types~\textup{(S)}, \textup{(M)} and~\textup{(P)}. Let $w_\rho\in\N$ be weights and $D\in\N_{>0}$. Write $\sum_\rho w_\rho\ell_\rho(x)=\sum_e A_ex_e$ and $R=\sum_\rho w_\rho\gamma_\rho$. Then
\[
D\,|\cF|\ \le\ R+\sum_{e\not\dom\tau}\max\{0,\,D-A_e\}.
\]
\end{lemma}

\begin{proof}
We have $D\sum_ex_e=\sum_eA_ex_e+\sum_e(D-A_e)x_e$. The first sum is at most $R$ by Lemma~\ref{lem:valid}. In the second, $x_e=0$ when $e\dom\tau$ by~\textup{(T)}, and $(D-A_e)x_e\le\max\{0,D-A_e\}$ since $x_e\in\{0,1\}$.
\end{proof}

So if the right-hand side is less than $D(B+1)$, then $|\cF|\le B$.

\begin{example}[$r=2$, $n=7$, $B=11$]\label{ex:27}
Take $D=1$ and four inequalities, each with weight $1$: one shift, two pair and one matching inequality,
\[
x_{06}-x_{05}\le0,\qquad x_{24}+x_{05}\le1,\qquad x_{15}+x_{23}\le1,\qquad x_{05}+x_{12}+x_{34}\le2.
\]
The pairs are canonical: $\beta(\{0,5\})=\{2,4\}$ and $\beta(\{2,3\})=\{1,5\}$. Adding the four gives $x_{06}+x_{05}+x_{24}+x_{15}+x_{23}+x_{12}+x_{34}\le 4$. Of the $21$ edges, the $7$ edges $e\dom(2,5)$ are forbidden. Of the remaining $14$, seven have coefficient~$1$ and seven ($01,02,03,04,13,14,16$) have coefficient~$0$. Lemma~\ref{lem:cert} gives $|\cF|\le 4+7=11=U(7,2)$.
\end{example}

\begin{table}[ht]
\centering
\begin{tabular}{@{}ccrrrrrrr@{}}
\toprule
$r$ & $n$ & $B$ & $\binom{n}{r}$ & $D$ & shift & match & pair & $R+\text{gap}$ \\
\midrule
2 & 7  & 11   & 21   & 1   & 1    & 1    & 2   & 11 \\
3 & 10 & 64   & 120  & 2   & 11   & 16   & 13  & 128 \\
4 & 13 & 385  & 715  & 24  & 168  & 193  & 76  & 9253 \\
5 & 16 & 2366 & 4368 & 120 & 1236 & 1410 & 387 & 284032 \\
6 & 19 & 14756 & 27132 & 6 & 10963 & 787 & 5865 & 88537 \\
\midrule
4 & 12 & 330  & 495  & 1   & 0    & 72   & 38  & 330 \\
5 & 15 & 2002 & 3003 & 60  & 71   & 1036 & 178 & 120122 \\
6 & 18 & 12376 & 18564 & 2 & 4862 & 250 & 3948 & 24752 \\
\bottomrule
\end{tabular}
\caption{The certificates. The upper block gives the base cases $n=n_r$ of Theorem~\ref{thm:main}, with $B=U(n_r,r)$. The lower block gives the cases $n=3r$, with $B=\binom{3r-1}{r}$; these re-prove Kleitman's theorem for $k=3$, $r=4,5,6$. The columns ``shift'', ``match'' and ``pair'' count the inequalities with positive weight. The last column is the right-hand side of Lemma~\ref{lem:cert}; in every row it is less than $D(B+1)$. All pair inequalities are canonical, i.e.\ of the form $x_{\beta(c)}+x_c\le 1$ (in eight rows of the $(5,16)$ file the two sets are listed in the other order), and all matching inequalities partition $[3r]$.}
\label{tab:certs}
\end{table}

\begin{proposition}\label{prop:base}
$f(n_r;r,3)\le U(n_r,r)$ for $(r,n_r)\in\{(2,7),(3,10),(4,13),(5,16),(6,19)\}$. Moreover $f(12;4,3)\le\binom{11}{4}=330$, $f(15;5,3)\le\binom{14}{5}=2002$ and $f(18;6,3)\le\binom{17}{6}=12376$.
\end{proposition}

\begin{proof}
By Lemma~\ref{lem:shift} we may take $\cF$ left-shifted. Apply Lemma~\ref{lem:cert} with the certificates of Table~\ref{tab:certs}; they are listed in the ancillary files. In each case the right-hand side is less than $D(B+1)$. For $r=5$, for example, $120\,|\cF|\le 284032<284040=120\cdot2367$.
\end{proof}

Theorem~\ref{thm:main} follows from Propositions~\ref{prop:reduction} and~\ref{prop:base}.

\subsection{How the certificates were found, and why pair inequalities are needed}
For each base case we solved the LP that maximizes $\sum_ex_e$ subject to $0\le x\le 1$, inequality~\textup{(T)}, the cover relations of~\textup{(S)}, all matching inequalities on partitions of $[3r]$, and all canonical pair inequalities. We used the HiGHS dual simplex solver \cite{HiGHS}. For $(5,16)$ the LP has $4368$ variables (728 of them fixed to $0$), $15015$ cover inequalities, $4352$ distinct canonical pair inequalities and $126126$ partition inequalities. It solves in under a minute on a laptop. For $(6,18)$ and $(6,19)$ there are about $2.9\times10^6$ partition inequalities. There we used only partitions in which $0$ and $1$ lie in different parts (these are the partition inequalities that are tight at the $2$-star), generated them lazily, and solved with the HiGHS interior point method. In every case the optimum equals $U(n_r,r)$, and the optimal solution is the $2$-star, which is integral. We rounded the optimal dual to multiples of $1/D$ for the smallest $D$ in a short list that still gives a bound below $B+1$.

The pair inequalities are essential. For $(5,16)$:
\begin{itemize}
\item with~\textup{(S)} and~\textup{(M)} only, the constant vector $x\equiv 2/3$ is feasible, so the LP value is $\frac23\binom{16}{5}=2912$;
\item adding~\textup{(T)} lowers the value only to $2504.67$, with lazily separated matching inequalities;
\item adding the pair inequalities brings it to exactly $2366$.
\end{itemize}
For $(4,13)$, our earlier relaxations without pair inequalities have an integrality gap of $13$, which had to be closed by branching on a pivot edge. With pair inequalities the relaxation is tight. We also checked numerically that the pair-inequality LP gives exactly $U(n,4)$ for every $13\le n\le 21$, with no branching. These observations are consistent with a general barrier. Hughes~\cite[Thms.~13--14]{Hu26} shows that the relaxation given by \textup{(S)}, \textup{(T)}, \textup{(M)} and Kleitman's vertex-deletion cuts has optimum above $U(3r+1,r)$ for every $r\ge 4$, and asks for constraints that overcome this barrier. His barrier solutions violate~\textup{(P)}: we checked this for his first solution at $r=4,5$ and his second at $r=7,8$. With~\textup{(P)}, the relaxation is exactly tight for $r=4,5,6$, and also for $r=7$ (Remark~\ref{rem:r7}).

\section{Formal verification}\label{sec:lean}

The whole proof is formalized in Lean~4 \cite{Lean4} using Mathlib \cite{Mathlib}, in the files \texttt{Erdos1020K3.lean} ($r\le5$) and \texttt{Erdos1020K3R6.lean} ($r=6$). The formal statements concern
\[
\texttt{matchingFreeMax}\ n\ r\ k=\sup\{|\cF|:\cF\subseteq\tbinom{\mathrm{Fin}\,n}{r},\ \text{no $k$ pairwise disjoint members}\}.
\]
The main theorems are stated in the same form as the general conjecture:
\begin{align*}
\texttt{erdos\_1020\_k3\_r4} &:\ \forall n\ge 11,\ \ \texttt{matchingFreeMax}\ n\ 4\ 3=\max\Big\{\tbinom{11}{4},\ \tbinom{n}{4}-\tbinom{n-2}{4}\Big\},\\
\texttt{erdos\_1020\_k3\_r5} &:\ \forall n\ge 14,\ \ \texttt{matchingFreeMax}\ n\ 5\ 3=\max\Big\{\tbinom{14}{5},\ \tbinom{n}{5}-\tbinom{n-2}{5}\Big\},\\
\texttt{erdos\_1020\_k3\_r6} &:\ \forall n\ge 17,\ \ \texttt{matchingFreeMax}\ n\ 6\ 3=\max\Big\{\tbinom{17}{6},\ \tbinom{n}{6}-\tbinom{n-2}{6}\Big\}.
\end{align*}
\begin{sloppypar}Together these give Corollary~\ref{cor:emc}. The upper bounds of Theorem~\ref{thm:main} for $r\le5$ are \texttt{emc\_k3\_theorem\_1\_1}. The twenty-one values in the intermediate ranges are recorded in \texttt{erdos\_1020\_k3\_open\_cases} (for $r=4,5$) and in \texttt{erdos\_1020\_k3\_r6\_open\_cases} (for $r=6$).\end{sloppypar}

\begin{itemize}
\item \emph{General lemmas.} Shifting (via Mathlib's $UV$-compressions), Lemma~\ref{lem:link}, Pascal's rule, the $4$-uniform lower bounds and a balanced-binary-tree certificate checker for inequalities~\textup{(S)}, \textup{(T)} and~\textup{(M)} are imported from an earlier development for $r=4$. Only its definitions and general lemmas are used, not its base-case bounds.
\item \emph{Pair inequalities.} We add a checker for inequality~\textup{(P)} and prove it sound. Each pair row carries its witnesses $a,b$; the checker verifies $e\dom a$, $e\dom b$ and the pairwise disjointness of $a,b,c$, then updates the coefficients. We also prove the soundness of the extended certificate checker, and the $5$-uniform lower bounds.
\item \emph{Certificates and recursion.} The six certificates with $r\le5$ are checked by kernel reduction (\texttt{rfl}), without \texttt{native\_decide}. The recursion of Proposition~\ref{prop:reduction} then runs $r=2\to3\to4\to5\to6$ using only the certificates of Table~\ref{tab:certs}.
\item \emph{Chunked checking for $r=6$.} The certificates for $(6,18)$ and $(6,19)$ are too large to check in a single kernel reduction on a laptop. The edge tree is therefore given as a literal, and three kernel checks show that it has the right depth, that every leaf is an increasing $6$-subset of $[n]$, and that its leaves, read left to right, are exactly the $6$-subsets of $[n]$. The rows are split into blocks of at most $4000$. Each block is a separate kernel check (\texttt{decide +kernel}) between two literal coefficient trees. A single soundness theorem, proved once, combines the blocks.
\end{itemize}
The $r\le5$ file checks in about two minutes on a laptop, and the $r=6$ development in about 40 minutes. For each main theorem, the command \texttt{\#print axioms} reports only the three standard axioms
\texttt{propext},
\texttt{Classical.choice} and
\texttt{Quot.sound}.

Independently of Lean, a short Python program, using exact integers and no solver, re-checks every inequality of all ten certificates (the eight of Table~\ref{tab:certs} and the two of Remark~\ref{rem:r7}) and the arithmetic of the recursion.

\section{Concluding remarks}

The method extends to other cases. For $k=3$, the link recursion reduces any fixed $r$ to one base case per uniformity, and the obstruction is computational.

\begin{remark}[$r=7$]\label{rem:r7}
The same method gives the case $r=7$. We found certificates for $(7,21)$, with $D=1$ and $94187$ inequalities, and for $(7,22)$, with $D=120$ and $134757$ inequalities; in both the pair-inequality LP is again exactly tight. With Theorem~\ref{thm:main} for $r=6$ and the recursion, they give $f(n;7,3)=U(n,7)$ for all $n\ge22$, and hence the conjecture for $k=3$, $r=7$ and all $n\ge20$; the range $22\le n\le 32$ was open. These certificates are included in the ancillary files and pass the exact checker, but they are not formalized in Lean, so we do not include $r=7$ in our main results.
\end{remark}

For larger $k$, Lemma~\ref{lem:link} has an analogue requiring $n\ge kr$, and pair inequalities generalize to ``$j$-tuple inequalities'' $\sum_{i\le j}x_{e_i}\le j-1$. Here the down-sets of $e_1,\dots,e_j$ together contain a $k$-matching.

\begin{question}\label{q:tight}
Is the LP given by~\textup{(S)}--\textup{(P)} exactly tight, with value $U(3r+1,r)$, for every $r\ge 2$ at $n=3r+1$? This holds for $2\le r\le 7$. If so, the case $k=3$ of the Erd\H{o}s Matching Conjecture would reduce to a statement about linear programming duality.
\end{question}

\subsection*{Data availability}
\begin{sloppypar}The ancillary files contain the eight certificates of Table~\ref{tab:certs}, the two $r=7$ certificates of Remark~\ref{rem:r7} (files \texttt{cert\_r\{r\}\_n\{n\}.json}), the exact checker \texttt{scripts/verify\_certificates.py}, the LP scripts, and a standalone Lean project (\texttt{lean/}).\end{sloppypar}

\subsection*{Use of AI}
The author formulated the problem scope and designed the proof architecture: the reduction via left-shifting and the link recursion to finite base cases, the $0/1$ LP formulation, and the pair inequality~\textup{(P)}, which eliminates the fractional obstruction at $r=5$. The author also directed the extension of the method to $r=6,7$, specified the mathematical results to be formalized, checked the mathematical proofs by hand, and determined the framing of the paper.

Under the author's direction, AI systems (Google's Gemini~4 Carbon and Gemini~4 Hydrogen, and Anthropic's Claude Opus~5.5) were used to write the HiGHS LP and separation code and exact certificate checkers; identify the $x\equiv 2/3$ obstruction and test LP tightness for $13\le n\le 21$ (motivating Question~\ref{q:tight}); implement lazy partition generation and compute the dual certificates for $(6,18)$, $(6,19)$, $(7,21)$, and $(7,22)$; draft the proofs of Lemma~\ref{lem:canonical}, the validity of~\textup{(P)}, and the reduction to partition inequalities (all verified by the author); and write the Lean~4 formalization. AI tools also assisted with literature checks and initial drafting, with the final text revised by the author. All formal theorems are verified by the Lean~4 kernel, and the author takes full responsibility for the content.

\end{document}